\documentclass{amsart}
\usepackage[T5,OT1]{fontenc}
\usepackage[hyperref]{waynemath}
\usepackage{waynealgtop}
\usepackage[all, cmtip]{xy}
\usepackage{caption}

\makeatletter
	\let\c@equation\c@theorem
\makeatother
\numberwithin{equation}{section}

\makeatletter
	\renewcommand\subsection{\@startsection{subsection}{2}%
		\z@{.5\linespacing\@plus.7\linespacing}{.5\linespacing}%
		{\normalfont\bfseries}}
\makeatother

\newcommand{\makebibliography}{
	\newpage
	\bibliographystyle{plain}
	\bibliography{\jobname-generated}
}

\newcommand{\Sq}{\mathrm{Sq}}

\title[The Length of Kervaire Differentials]{The Length of Kervaire Differentials\\
	in the Adams Spectral Sequence}
\author{Weinan Lin}
\address{Shanghai Center for Mathematical Sciences, Fudan University, Shanghai, China, 200433}
\email{linweinan@fudan.edu.cn}
\date{}

\hypersetup{
	pdftitle={The Length of Kervaire Differentials in the Adams Spectral Sequence},
	pdfsubject={The mod-two Adams spectral sequence and the operation Sq0}
}

\begin{document}
\begin{abstract}
	For $i\ge 7$, let $d_{r_i}$ be the nonzero differential supported by $h_i^2$ in the mod-$2$ Adams spectral sequence of the sphere. Its existence follows from the work of Hill, Hopkins and Ravenel \cite{HHR}.
	We prove that $\liminf_{i\to\infty}r_i/i\ge 1/2$ by showing that the relevant $\Ext$ groups vanish, thus disproving the Uniform Doomsday Conjecture of Burklund and Xu \cite{BX}.
	The key observation is that $\Ext_{\sA}^{s,2^j}(\bF_2,\bF_2)=0$ for $s\ge 3$ and $j\ge 2s-4$.
	The proof combines a nilpotence bound for $\Sq^0$ from the Lambda algebra with an injectivity result from the Cartan--Eilenberg spectral sequence.
	We then use the same spectral sequence to extend the vanishing to internal degrees just above a power of two.
\end{abstract}
\maketitle
\setcounter{tocdepth}{2}
\tableofcontents

\section{Introduction}
Let $\sA$ be the mod-$2$ Steenrod algebra.
In the Adams spectral sequence of the sphere we have
$$E_2^{s,t}=\Ext_{\sA}^{s,t}(\bF_2, \bF_2),\qquad d_r: E_r^{s,t}\longrightarrow E_r^{s+r,t+r-1},$$
where $t$ is the internal degree.
Consider the Hopf class $h_i\in E_2^{1,2^i}$.
For $0\le i\le 3$, it is classical that $h_i^2$ survives to the $E_\infty$-page.
The survival of $h_4^2$ and $h_5^2$ was proved by Mahowald--Tangora \cite{MT} and Barratt--Jones--Mahowald \cite{BJM}, respectively.
Lin--Wang--Xu \cite[Theorem~1.4]{LWX} resolved the last open case of the Kervaire invariant problem by proving that $h_6^2$ survives.

By the theorem of Hill, Hopkins and Ravenel \cite[Theorem~1.1]{HHR}, $h_i^2$ does not survive for $i\ge 7$.
No differential can hit $h_i^2$ and thus there is a unique $r_i$ such that $d_{r_i}(h_i^2)\neq 0$.

Burklund and Xu proved that $r_i\ge 5$ and pointed out the possibility that the lengths grow without bound \cite[Corollary~1.14 and Section~7, footnote~6]{BX}.
We prove that $r_i$ tends to infinity and give a lower bound for its rate of growth. This implies that the Uniform Doomsday Conjecture of Burklund and Xu \cite{BX} is false.
For $n>0$ let $\ell(n)=\lfloor\log_2 n\rfloor+1$ and put $\ell(0)=0$.

\begin{theorem}\label{thm:main}
	For $R\ge 2$ we have $r_i>R$ if $i\ge 2R+2+\ell(R-1)$.
	In particular,
	$$\liminf_{i\to\infty}\frac{r_i}{i}\ge\frac12.$$
\end{theorem}

The next theorem rules out the targets of short differentials for degree reasons.

\begin{theorem}\label{thm:gap}
	Let $u\ge 0$ and $s\ge u+3$.
	Then
	$$E_2^{s,2^j+u}=0\qquad\text{if }j\ge 2s+\ell(u)-1.$$
\end{theorem}

The bound $s-u\ge 3$ is sharp. Indeed, for $s=3$ and $u=1$, Adams's differential (see \cite[Theorem~1.2]{BX}) gives
$$0\ne d_2(h_j)=h_0h_{j-1}^2\in E_2^{3,2^j+1}\qquad(j\ge 4).$$

\begin{proof}[Proof of Theorem~\ref{thm:main}]
	The target of $d_r(h_i^2)$ is a subquotient of $E_2^{r+2,2^{i+1}+r-1}$.
	Here $s=r+2$ and $u=r-1$, so $s-u=3$.
	For $2\le r\le R$ the hypothesis on $i$ gives $i+1\ge 2(r+2)+\ell(r-1)-1$.
	Thus the target is zero by Theorem~\ref{thm:gap}.
	If $r_i\le i$, then
	$$i<2r_i+2+\ell(r_i-1)\le 2r_i+2+\ell(i).$$
	This gives the second assertion since $\ell(i)/i$ tends to zero.
\end{proof}

The theorem that inspired this research is the following.

\begin{theorem}\label{thm:power-vanishing}
	For $s\ge 3$ and $j\ge 2s-4$ we have $E_2^{s,2^j}=0$.
\end{theorem}

In Section~\ref{sec:lambda} we prove a uniform nilpotence bound for $\Sq^0$ (Theorem~\ref{thm:power}) by associating symmetric polynomials to monomials in the Lambda algebra.
In Section~\ref{sec:ce} we combine this bound with an injectivity result from the Cartan--Eilenberg spectral sequence to prove Theorem~\ref{thm:power-vanishing}.
We then extend the vanishing to internal degrees just above a power of two to prove Theorem~\ref{thm:gap}.

\subsection{Acknowledgements}
The author thanks Guozhen Wang and Zhouli Xu for helpful discussions and J.~Peter May for suggesting the study of the Adams differentials supported by $h_i^2$ for $i\ge 7$.
The author is partially supported by grants NSFC-12501085 and NSFC-12526206.

\subsection{AI Use Declaration}
In computations with his C++ program \texttt{SSeqCpp} on the May spectral sequence in the first few Adams filtrations, the author observed a pattern of vanishing on the May $E_\infty$-page in Adams filtrations $3\le s\le 6$ at large internal degrees of the form $2^j$. This was confirmed by further computations specifically at bidegrees $(s, 2^j)$ in $3\le s\le 13$.
This led him to conjecture Theorem~\ref{thm:power-vanishing}.

When asked to help prove the conjecture, to the author's surprise, AI also suggested a connection with the growth of the length of the Adams differentials supported by $h_i^2$, $i\ge 7$.
The author had previously discussed the fate of these classes
with AI and had left a manuscript on this topic in the same
working directory.
This may have helped AI recognize the connection.
AI has played a substantial role in developing and completing the proofs of both the author's conjecture (Theorem \ref{thm:power-vanishing}) and the growth of the Adams differentials (Theorem \ref{thm:main}).
The author has fully reviewed and revised the proofs. The author takes full responsibility for the correctness of the arguments presented in this paper.

\section{The Nilpotence Theorem via the Lambda Algebra}\label{sec:lambda}

Let $F=\Sq^0: E_2^{s,t}\to E_2^{s,2t}$ be the power operation induced by the Frobenius on the dual Steenrod algebra.
The main step in the proof of Theorem~\ref{thm:power-vanishing} is a uniform nilpotence bound for $F$ in internal degrees that are powers of two.

\begin{theorem}\label{thm:power}
	For $s\ge 3$ and $j\ge 0$ the homomorphism
	$$F^{s-3}: E_2^{s,2^j}\longrightarrow E_2^{s,2^{j+s-3}}$$
	is zero.
\end{theorem}

{\fontencoding{T5}\fontfamily{lmr}\selectfont Hưng} asked whether, for fixed $s$, the least $n$ such that $F^n z=0$ is bounded uniformly over all $F$-nilpotent classes $z\in E_2^{s,*}$ \cite[Question~(c), p.~203]{Palmieri}.
Theorem~\ref{thm:power} gives the bound $s-3$ for all classes of internal degree $2^j$ when $s\ge 3$.

We reduce Theorem~\ref{thm:power} to proving that certain auxiliary complexes $C_j$ have zero cohomology in lengths at least three.
We represent cochains by symmetric polynomials and define a map $H$ of degree $-1$.
In lengths at least two we obtain $dH+Hd=1+\rho$, where $\rho$ takes values in a subcomplex $J_j$.
A mapping cone description of $J_j$ lets us correct $H$ to a contracting homotopy in lengths at least three.

\subsection{Lambda Algebra}
For $a\ge 1$ write $l_a=\lambda_{a-1}$ for the generator of the Lambda algebra $\Lambda$ in internal degree $a$.
With this indexing the power operation $F=\Sq^0$ is induced by $l_a\mapsto l_{2a}$.

We recall the presentation of the Lambda algebra and its differential in terms of these generators (see \cite[Sections~1 and 2]{Palmieri}).
The admissible monomials $l_{a_1}\cdots l_{a_s}$, $a_{i+1}<2a_i$, form a basis of $\Lambda$.
The internal degree is $\sum_i a_i$.
The differential is a derivation and
\begin{align}
	l_a l_{2a+c}&=\sum_{0\le h<c/2}\binom{c-1-h}{h}l_{a+c-h}l_{2a+h}\qquad(c\ge 0),\label{eq:lambda}\\
	\partial l_a&=\sum_{0<h<a/2}\binom{a-1-h}{h}l_{a-h}l_h.\label{eq:lambdad}
\end{align}
The cohomology of $\Lambda$ is $E_2^{*,*}$. The power operation $F:l_a\mapsto l_{2a}$ is an injective endomorphism of $\Lambda$ which commutes with $\partial$.
The class $h_i\in E_2\iso H\Lambda$ is represented by $l_{2^i}$.

We introduce an auxiliary cochain complex that helps us identify boundaries in $\Lambda$.
Let $C$ be the associative $\bF_2$-algebra generated by $e_a$ for $a\ge 1$ subject to the relations
\begin{equation}\label{eq:exchange}
	e_a e_{a+c}=\sum_{0\le h<c/2}\binom{c-1-h}{h}e_{a+2c-2h}e_{a+h}\qquad(c\ge 0).
\end{equation}
Write $C^s$ for the part of length $s$.

For $b=(b_1,\dots,b_s)$ with $b_i\ge 1$, we define the weight function
\begin{equation}\label{eq:weight}
	w(e_{b_1}\cdots e_{b_s})=w(b)=\sum_{i=1}^s 2^{i-1}b_i.
\end{equation}
The empty word $1$ has weight zero. If $x$ has length $s$, then $w(xy)=w(x)+2^s w(y)$. It is easy to see that the relations (\ref{eq:exchange}) preserve weight, so $C^s$ is graded by weight.

Each replacement in (\ref{eq:exchange}) increases the index sequence lexicographically among the finitely many words of the same length and weight.
Thus the words $e_{b_1}\cdots e_{b_s}$ with $b_1>\cdots>b_s>0$ span $C^s$.

We define a linear map $\iota\colon C\to\Lambda$ by
$$\iota(e_{b_1}\cdots e_{b_s})=l_{b_1}l_{2b_2}\cdots l_{2^{s-1}b_s},\qquad \iota(1)=1.$$
To see that $\iota$ is well defined, apply (\ref{eq:lambda}) to obtain
\begin{align*}
	\iota(e_a e_{a+c})&=l_a l_{2a+2c}
	=\sum_{0\le k<c}\binom{2c-1-k}{k}l_{a+2c-k}l_{2a+k}\\
	&=\sum_{0\le h<c/2}\binom{c-1-h}{h}\iota(e_{a+2c-2h}e_{a+h}).
\end{align*}
Here odd $k$ give zero and $\binom{2c-1-2h}{2h}=\binom{c-1-h}{h}$ in~$\bF_2$.
Applying $F^r$ gives the same relation after $r$ letters, so $\iota$ respects (\ref{eq:exchange}) in every position.
The strictly decreasing words map to distinct admissible monomials, so we know $\iota$ is also injective.

Via $\iota$ we regard $C$ as a graded subspace of $\Lambda$. Weight becomes internal degree, and $F$ acts on $C$ by doubling each index.
Set $d1=0$ and define recursively
\begin{equation}\label{eq:d}
	d(e_a x)=e_{2a}dx+\sum_{0<h<a/2}\binom{a-1-h}{h}e_{2a-2h}e_h x.
\end{equation}
By (\ref{eq:lambdad}) and $\iota(e_a x)=l_a F(\iota(x))$, induction gives $$\iota(dx)=F\partial\iota(x).$$
Thus $d$ is well defined on $C$ and $d^2=0$ since $F$ commutes with $\partial$.
By (\ref{eq:d}) it satisfies the twisted Leibniz rule $$d(xy)=(dx)y+F(x)dy.$$

For $j\ge 0$ set $C_j^0=0$ and let $C_j^s$ be the subspace of $C^s$ of weight $2^{s+j-1}$ for $s\ge 1$.
Since $d$ increases length by one and doubles weight, $C_j^\bullet$ is a subcomplex of $C$.

The following proposition, proved in Subsection~\ref{sec:polynomial}, implies Theorem~\ref{thm:power}.
\begin{proposition}\label{prop:C}
	We have $\mathrm{H}^s C_j=0$ for $s\ge 3$ and $j\ge 0$.
\end{proposition}

\begin{proof}[Proof of Theorem~\ref{thm:power} assuming Proposition~\ref{prop:C}]
	Let $z\in\Lambda^{s,2^j}$ be a cycle.
	Taking $b_i=2^{s-i}a_i$ for each monomial $l_{a_1}\cdots l_{a_s}$ in $z$ shows that $F^{s-1}z$ is a cycle in $C_j^s$.
	Write $F^{s-1}z=dy$ for $y\in C_j^{s-1}$.
	The first index of each term of $y$ is even by (\ref{eq:weight}), since $2^{s+j-2}$ is even.
	All the other indices in the Lambda algebra are even by definition.
	Hence $y=Fx$ for some $x\in\Lambda$ and
	$$F^{s-1}z=F\partial(Fx)=F^2\partial x.$$
	Cancelling $F^2$ on cochains gives $F^{s-3}z=\partial x$.
\end{proof}

\begin{remark}
	For $s=4$ one application of $F$ is necessary since $h_0^4\in E_2^{4,4}$ is nonzero but $F(h_0^4)=h_1^4=0$ in $E_2^{4,8}$.
\end{remark}

\subsection{Symmetric polynomials}\label{sec:polynomial}
We construct a map of degree $-1$ on $C_j$ by taking a coefficient in one variable.
Let $\widetilde C$ be defined as $C$ with $a=0$ also allowed in the generators and relations (\ref{eq:exchange}).

For an ordered list of variables $X_1,\dots,X_s$ put $W_i=\Span_{\bF_2}\{X_1,\dots,X_i\}$ and $W_0=\{0\}$.
For an indeterminate $T$ define
$$P_i(T)=\prod_{v\in W_i}(T+v),\qquad V_i=P_{i-1}(X_i)\quad(i\ge 1).$$
The polynomial $P_0(T)=T$ is additive.
Assuming $P_{i-1}$ is additive, we use $W_i=W_{i-1}\amalg(X_i+W_{i-1})$ to obtain
\begin{align*}
	P_i(T)&=\prod_{v\in W_{i-1}}\bigl[(T+v)(T+X_i+v)\bigr]\\
	&=P_{i-1}(T)P_{i-1}(T+X_i)\\
	&=P_{i-1}(T)\bigl(P_{i-1}(T)+P_{i-1}(X_i)\bigr)\\
	&=P_{i-1}(T)^2+V_iP_{i-1}(T).
\end{align*}
Since squaring is additive in characteristic two, $P_i$ is additive as well.

For $b_i\ge 0$ define
$$\Phi(e_{b_1}\cdots e_{b_s})=\sum_{\sigma\in\Sigma_s}\sigma(V_1^{b_1}\cdots V_s^{b_s})\in \bF_2[X_1,\dots,X_s],$$
where $\Sigma_s$ is the symmetric group on $s$ letters acting by permuting the variables $X_1,\dots,X_s$.
This polynomial is homogeneous of degree $w(b)$.
The empty word represents $1$.

\begin{lemma}\label{lem:phi}
	The map $\Phi$ respects the relation (\ref{eq:exchange}) for $a\ge 0$ and induces a linear injection
	$\widetilde C^s\to\bF_2[X_1,\dots,X_s]^{\Sigma_s}$.
\end{lemma}

\begin{proof}
	We first show that $\Phi$ respects (\ref{eq:exchange}).
	For $a,c\ge 0$ and arbitrary words $u,v$, possibly empty, we must prove
	$$\Phi(u e_a e_{a+c}v)=\sum_{0\le h<c/2}\binom{c-1-h}{h}\Phi(u e_{a+2c-2h}e_{a+h}v).$$
	Let $s$ be the length of $u e_a e_{a+c}v$.
	If $u$ has length $i-1$, the letters $e_a$ and $e_{a+c}$ occupy positions $i$ and $i+1$.
	They contribute the factor $V_i^a V_{i+1}^{a+c}$ to the summand indexed by the identity.
	Let $\tau$ interchange $X_i$ and $X_{i+1}$, and pair the summands indexed by $\sigma$ and $\sigma\tau$ in each sum over $\Sigma_s$.
	It suffices to prove the equality for the pair $\{1,\tau\}$, since applying $\sigma$ then gives it for $\{\sigma,\sigma\tau\}$.

	Put $A=V_i=P_{i-1}(X_i)$ and $B=P_{i-1}(X_{i+1})$.
	Substituting $T=X_{i+1}$ in the recurrence for $P_i$ gives
	\begin{align*}
		V_{i+1}=P_i(X_{i+1})
		&=P_{i-1}(X_{i+1})^2+V_iP_{i-1}(X_{i+1})\\
		&=B^2+AB=B(A+B).
	\end{align*}
	The coefficients of $P_{i-1}$ involve only $X_1,\dots,X_{i-1}$, so $\tau$ interchanges $A$ and $B$. Thus
	\begin{align*}
		(V_i,V_{i+1})&=(A,B(A+B)),\\
		(\tau V_i,\tau V_{i+1})&=(B,A(A+B)).
	\end{align*}
	For $r<i$ or $r>i+1$, $\tau$ fixes $X_r$ and preserves $W_{r-1}$, so it fixes $V_r$.
	Thus the factors from $u$ and $v$ are common to all terms in this pair.
	We cancel them together with $\big(AB(A+B)\big)^a$, since $V_iV_{i+1}=AB(A+B)$ is fixed by $\tau$.

	The contribution of the pair on the left is now
	$$\big(B(A+B)\big)^c+\big(A(A+B)\big)^c.$$
	On the right the identity contributes
	$$S_c=S_c(A,B)=\sum_{0\le h<c/2}\binom{c-1-h}{h}A^{2c-2h}\big(B(A+B)\big)^h,$$
	and $\tau$ contributes $S_c(B,A)$.
	To evaluate the sum, note that $S_0=0$, $S_1=A^2$, and Pascal's identity gives
	$$S_c=A^2 S_{c-1}+A^2B(A+B)S_{c-2}\qquad(c\ge 2).$$
	The polynomials $AB$ and $A(A+B)$ have sum $A^2$ and product $A^2B(A+B)$.
	Hence the sum of their $c$th powers satisfies the same recurrence with the same initial values.
	It follows that
	\begin{align*}
		S_c(A,B)&=(AB)^c+\big(A(A+B)\big)^c,\\
		S_c(B,A)&=(AB)^c+\big(B(A+B)\big)^c.
	\end{align*}
	The two copies of $(AB)^c$ cancel, giving the desired equality.

	We now prove injectivity. As in $C$, the strictly decreasing words span $\widetilde C$.
	By homogeneity it suffices to prove linear independence of their images at each fixed weight $N$.
	We induct on the length $s$. For $s=0$ the empty word maps to~$1$.

	Let $b_1>\cdots>b_s\ge 0$ with $s\ge 1$ and $w(b)=N$.
	We will recover the first index $b_1$ from the degree of $\Phi(e_{b_1}\cdots e_{b_s})$ in $X_s$.
	In the summand indexed by $\sigma$, let $r$ be the position of $X_s$ in $X_{\sigma(1)},\dots,X_{\sigma(s)}$, so $\sigma(r)=s$.
	For $i<r$, $\sigma(V_i)$ is independent of $X_s$, while all $2^{r-1}$ factors of $\sigma(V_r)$ are linear in $X_s$.
	For $i>r$, the space $\sigma(W_{i-1})$ contains $X_s$, so its elements occur in pairs $v,v+X_s$.
	Exactly one of the two factors $X_{\sigma(i)}+v$ and $X_{\sigma(i)}+v+X_s$ involves $X_s$.
	Thus the degree of this summand in $X_s$ is
	$$d_r=\deg_{X_s}\bigl(\sigma(V_1^{b_1}\cdots V_s^{b_s})\bigr)
	=2^{r-1}b_r+\sum_{i>r}2^{i-2}b_i.$$
	Since $d_r-d_{r+1}=2^{r-1}(b_r-b_{r+1})>0$, the largest possible degree is $d_1=(N+b_1)/2$.

	Only permutations with $\sigma(1)=s$ contribute to $X_s^{d_1}$.
	For each such permutation, $\sigma(V_1)=X_s$.
	For $i>1$ the leading coefficient of $\sigma(V_i)$ in $X_s$ is the product of the factors independent of $X_s$.
	This is $V_{i-1}$ formed on the list $X_{\sigma(2)},\dots,X_{\sigma(s)}$.
	Summing over all orderings of the remaining variables, we see that the coefficient of $X_s^{(N+b_1)/2}$ in $\Phi(e_{b_1}\cdots e_{b_s})$ is $\Phi(e_{b_2}\cdots e_{b_s})$.
	By induction this coefficient is nonzero, so the degree in $X_s$ is exactly $(N+b_1)/2$.

	Now suppose $\sum_b c_b\Phi(e_{b_1}\cdots e_{b_s})=0$ is a nontrivial relation among the images of strictly decreasing words of weight $N$.
	Let $m=\max\{b_1:c_b\ne 0\}$.
	Terms with $b_1<m$ have smaller degree in $X_s$, so taking the coefficient of $X_s^{(N+m)/2}$ gives
	$$\sum_{b_1=m}c_b\Phi(e_{b_2}\cdots e_{b_s})=0.$$
	Deleting the common first index $m$ leaves distinct strictly decreasing words of length $s-1$ and weight $(N-m)/2$.
	By induction all $c_b$ with $b_1=m$ vanish, contradicting the choice of $m$.
\end{proof}

Thus $C$ embeds in $\widetilde C$ since its basis remains linearly independent.
We identify words with their images under $\Phi$, retaining the product in $\widetilde C$.
For a list $X=(X_1,\dots,X_n)$ write $X_{\widehat i}$ for the list with $X_i$ omitted and let $Y_i$ be the list of $X_r^2+X_iX_r$, $r=1,\dots,i-1,i+1,\dots,n$.
For $f\in\widetilde C^{n-1}$ we have
\begin{equation}\label{eq:prefix}
	(e_a f)(X)=\Phi(e_a f)(X)=\sum_{i=1}^n X_i^a f(Y_i).
\end{equation}
In fact, write $Y=Y_1=(P_1(X_2),\dots,P_1(X_n))$, where $P_1(T)=T^2+X_1T$.
For $1\le j<n$, let $U=\Span_{\bF_2}\{X_k:2\le k\le j\}$.
The additive map $P_1$ has kernel $\{0,X_1\}$, so it maps $U$ bijectively onto the span of the first $j-1$ entries of $Y$.
Pairing $v$ with $v+X_1$ in $W_j$ gives
\begin{align*}
	V_{j+1}(X)&=\prod_{v\in U}(X_{j+1}+v)(X_{j+1}+v+X_1)\\
	&=\prod_{v\in U}\bigl(P_1(X_{j+1})+P_1(v)\bigr)\\
	&=\prod_{w\in P_1(U)}\bigl(P_1(X_{j+1})+w\bigr)=V_j(Y).
\end{align*}
Applying $\sigma\in\Sigma_n$ with $\sigma(1)=i$ gives
$$\sigma(V_1)=X_i,\qquad \sigma(V_{j+1})=V_j(\sigma(Y)).$$
As $\sigma$ ranges over these permutations, $\sigma(Y)$ runs through all orderings of $Y_i$ exactly once.
For $f=e_{b_2}\cdots e_{b_n}$, the definition of $\Phi$ therefore gives
\begin{align*}
	\sum_{\substack{\sigma\in\Sigma_n\\ \sigma(1)=i}}
	\sigma(V_1^a V_2^{b_2}\cdots V_n^{b_n})
	&=X_i^a\Phi(e_{b_2}\cdots e_{b_n})(Y_i)\\
	&=X_i^a f(Y_i).
\end{align*}
Summing over $i$ and using linearity proves (\ref{eq:prefix}).

On the other hand, appending $e_0$ gives 
$$(fe_0)(X)=\sum_i f(X_{\widehat i}).$$
By (\ref{eq:exchange}) and (\ref{eq:d}), $e_0e_a=d(e_a)+e_{2a}e_0$ for $a\ge 1$.
The twisted Leibniz rule then gives $e_0f=df+F(f)e_0$ for $f\in C$.
Since $\Phi(F(f))=\Phi(f)^2$, we obtain
\begin{equation}\label{eq:poly}
	(df)(X)=\sum_i\big(f(Y_i)+f(X_{\widehat i})^2\big).
\end{equation}

For $f\in C^s$ with $s\ge 1$, write $T=X_s$ and $X=(X_1,\dots,X_{s-1})$.
Let $f_k$ be the coefficient of $T^k$ in $f(T,X)$, so that by symmetry
$$f(X,T)=f(T,X)=\sum_{k\ge 0} f_k(X)T^k.$$

\begin{lemma}\label{lem:coeff}
	For every $k\ge 0$ we have $f_k\in C^{s-1}$.
	If $f$ is homogeneous of weight $m$, then each nonzero $f_k$ has weight $m-k$.
\end{lemma}

\begin{proof}
	It suffices to take $f=e_{b_1}\cdots e_{b_s}$ with all $b_i>0$.
	Consider a summand of $\Phi(f)$ and remove $T$ from the corresponding ordering.
	Form $V_i$ and $P_i$ on the resulting ordered list of variables in $X$.
	As in the proof of (\ref{eq:prefix}), the $i$th variable of this shorter list contributes a positive power of
	$$V_i\qquad\text{or}\qquad V_i^2+V_iP_{i-1}(T),$$
	according to whether it precedes or follows $T$ in the original ordering.
	The variable $T$ itself contributes a power of one of the $P_i(T)$.
	The recurrence for $P_i$ implies that $P_i(T)\in\bF_2[V_1,\dots,V_i,T]$.
	Thus the summand belongs to
	$$V_1\cdots V_{s-1}\,\bF_2[V_1,\dots,V_{s-1},T].$$
	For each fixed position of $T$, summing over all orderings of $X$ gives a polynomial in $T$ with coefficients in $C^{s-1}$ by the definition of $\Phi$.
	Hence $f_k\in C^{s-1}$ for every $k$.
	The assertion on weight follows from homogeneity.
\end{proof}

Put $N=2^{s+j-1}$.
For $s\ge 2$ let $J_j^s$ be the subspace of $C_j^s$ spanned by
\begin{equation}\label{eq:J}
	e_{N-2q}x,\qquad w(x)=q,\quad q=1,2,4,\dots,N/4,
\end{equation}
where $x$ is a strictly decreasing word of length $s-1$ in $C$.
The sum is direct since the first index of $x$ is at most $q<N-2q$.
Put $J_j^1=0$.

\begin{lemma}\label{lem:coefficient}
	Let $Hf=f_{N/2}$ on $C_j^s$ for $s\ge 2$ and put $H=0$ in length one.
	Then $H$ has degree $-1$ and in lengths at least two
	\begin{equation}\label{eq:homotopy}
		dH+Hd=1+\rho
	\end{equation}
	where 
	$$\rho(f)=\sum_{q=1,2,4,\dots,N/4}e_{N-2q}f_{N-q}.$$
	The map $\rho$ takes values in $J_j^s$ and restricts to an isomorphism on $J_j^s$.
\end{lemma}

\begin{proof}
	Let $f\in C_j^s$ with $s\ge 2$.
	By Lemma~\ref{lem:coeff}, $Hf=f_{N/2}$ belongs to $C_j^{s-1}$ and $f_{N-q}$ lies in the weight $q$ component of $C^{s-1}$.
	Thus $\rho(f)\in J_j^s$.

	Since $df$ has weight $2N$, we have $H(df)=(df)_N$.
	In (\ref{eq:poly}) we choose one variable at a time from $(T,X_1,\dots,X_s)$.
	Writing the term for $T$ separately gives
	\begin{align*}
		(df)(T,X)
		&=f(X_1^2+TX_1,\dots,X_s^2+TX_s)+f(X)^2\\
		&\quad+\sum_{i=1}^s\bigl(f(T^2+X_iT,Y_i)+f(T,X_{\widehat i})^2\bigr),
	\end{align*}
	where $X=(X_1,\dots,X_s)$ and $Y_i=(X_r^2+X_iX_r)_{r\ne i}$.
	In the first line $f(X)^2$ is independent of $T$.
	By homogeneity, taking $TX_r$ from each factor $X_r^2+TX_r$ gives $f(X)$ as the coefficient of $T^N$.

	In the second line, expand $f$ in its first variable.
	Since $s\ge 2$ and every monomial of $f$ contains all $s$ variables, $f_N=0$.
	Thus for each $i$ we have
	\begin{align*}
		&f(T^2+X_iT,Y_i)+f(T,X_{\widehat i})^2\\
		&\qquad=\sum_{k=0}^{N-1}\bigl(T^k(T+X_i)^k f_k(Y_i)+T^{2k}f_k(X_{\widehat i})^2\bigr).
	\end{align*}

	Terms with $k<N/2$ have degree less than $N$ in $T$.
	For $k=N/2$, summing the contributions over $i$ gives
	$$\sum_i\bigl(f_{N/2}(Y_i)+f_{N/2}(X_{\widehat i})^2\bigr)=(d(Hf))(X)$$
	by (\ref{eq:poly}).
	For $k>N/2$, write $k=N-q$ with $0<q<N/2$.
	Only the first term contributes, and the coefficient of $T^q$ in $(T+X_i)^{N-q}$ is $\binom{N-q}{q}X_i^{N-2q}$.
	Summing over $i$ and applying (\ref{eq:prefix}) gives
	$$H(df)+d(Hf)=f+\sum_{0<q<N/2}\binom{N-q}{q}e_{N-2q}f_{N-q}.$$
	Since $N-q=(N-1)-(q-1)$, the binomial coefficient is odd precisely when $q$ and $q-1$ have disjoint binary supports.
	This holds exactly when $q$ is a power of two.
	The sum is therefore $\rho(f)$, proving (\ref{eq:homotopy}).

	For $f=e_{N-2q}x$ as in (\ref{eq:J}), the proof of Lemma~\ref{lem:phi} gives
	$$f_{N-q}=x,\qquad f_k=0\quad(k>N-q).$$
	Hence $\rho(f)$ is $f$ plus terms indexed by larger values of $q$, so $\rho$ restricts to an isomorphism on $J_j^s$.
\end{proof}

\begin{remark}
	There is an interesting connection to Kuhn's proof of the Whitehead conjecture \cite{Kuhn}.
	We introduced $C^s$ to study the iterates of $\Sq^0$ in the Lambda algebra.
	It is striking that the same polynomials that represent these cochains also describe the mod-$2$ cohomology of the spectra $L(s)$ arising from the symmetric product filtration of the sphere spectrum \cite[Section~1.4]{Kuhn}.

	The sum over $\Sigma_s$ in the definition of $\Phi$ is the first step in applying the Steinberg idempotent.
	Summing further over the substitutions $X_i\mapsto X_i+v_i$, with $v_i\in W_{i-1}$, gives an isomorphism of graded vector spaces
	$$C^s\cong H^*(L(s);\bF_2),$$
	where $C^s$ is graded by weight (see \cite[Proposition~2.1]{NS} for the cohomology basis).

	Under this identification $C_j^s$ corresponds to $H^{2^{s+j-1}}(L(s);\bF_2)$.
	Thus our differential doubles the cohomological degree, whereas the maps in the Whitehead sequence preserve it.

	The two proofs of exactness nevertheless have a common idea.
	Kuhn constructs maps $h$ in the direction opposite to the differential $\delta$ on the associated infinite loop spaces and shows that $\delta h+h\delta$ is a homotopy equivalence \cite[Theorem~1.1]{Kuhn}.
	Here, taking a single coefficient gives $H$ with $dH+Hd=1+\rho$ in lengths $s\ge 2$.
	We will cancel the extra term $\rho$ by contracting $J_j$ in lengths $s\ge 3$.
\end{remark}

\begin{proof}[Proof of Proposition~\ref{prop:C}]
	Write $H_j$ and $\rho_j$ for the maps of Lemma~\ref{lem:coefficient} on $C_j$.
	We will modify $H_j$ to obtain a homotopy $\widetilde H_j$ satisfying
	$d\widetilde H_j+\widetilde H_jd=1$ in lengths $s\ge 3$.
	We may assume $j\ge 1$ since $C_0^s=0$ for $s\ge 2$.

	By (\ref{eq:homotopy}), $\rho_j$ commutes with $d$ in lengths at least two.
	Since $\rho_j(C_j^s)=J_j^s$ in these lengths, $J_j$ is a subcomplex of $C_j$.
	On the summand of index $q$ in (\ref{eq:J}) we have
	\begin{equation}\label{eq:tail}
		d(e_{N-2q}x_q)=e_{2N-4q}dx_q+\sum_{Q=4q,8q,\dots,N/2}e_{2N-2Q} e_{Q-2q}x_q.
	\end{equation}
	Indeed the coefficient of a split at $h$ in (\ref{eq:d}) is odd precisely when $h$ and $2q+h$ have disjoint binary supports.
	Thus $2q\mid h$ and $h/(2q)$ is of the form $2^k-1$.
	The bound $0<h<N/2-q$ gives the indicated values of $Q=2q+h$.

	For $s\ge 2$ identify $J_j^s$ with $C_{j-1}^{s-1}\oplus J_{j-1}^s$ by
	$$\sum_q e_{N-2q}x_q\longmapsto \left(x_{N/4},\ \sum_{q\le N/8} e_{N/2-2q}x_q\right).$$
	Then (\ref{eq:tail}) gives
	\begin{equation}\label{eq:cone}
		d(x,u)=(dx+u,du).
	\end{equation}
	Indeed $Q=N/2$ gives $dx+u$ and smaller $Q$ give (\ref{eq:tail}) with $N$ replaced by $N/2$.

	We first construct a homotopy on $J_j$.
	By Lemma~\ref{lem:coefficient}, for $r\ge 2$ we have a projection
	$$p=\bigl(\rho_{j-1}|_{J_{j-1}^r}\bigr)^{-1}\rho_{j-1}
	\colon C_{j-1}^r\longrightarrow J_{j-1}^r.$$
	Since $\rho_{j-1}$ commutes with $d$, so does $p$.
	By construction $p$ is the identity on $J_{j-1}^r$ and $\rho_{j-1}(1+p)=0$.

	For $s\ge 3$ define $K_j\colon J_j^s\to J_j^{s-1}$ in the coordinates of (\ref{eq:cone}) by
	$$K_j(x,u)=\bigl(H_{j-1}(1+p)x,px\bigr).$$
	Here $x$ has length $s-1\ge 2$, so (\ref{eq:homotopy}) applies to $(1+p)x$.
	Using (\ref{eq:cone}) and $pu=u$, we obtain
	\begin{align*}
		(dK_j+K_jd)(x,u)
		&=\bigl((dH_{j-1}+H_{j-1}d)(1+p)x+px,u\bigr)\\
		&=\bigl((1+\rho_{j-1})(1+p)x+px,u\bigr)\\
		&=(x,u).
	\end{align*}

	Finally, put $\widetilde H_j=H_j+K_j\rho_j\colon C_j^s\to C_j^{s-1}$ for $s\ge 3$.
	Since $\rho_j$ commutes with $d$ and takes values in $J_j$, we have
	\begin{align*}
		d\widetilde H_j+\widetilde H_jd
		&=dH_j+H_jd+(dK_j+K_jd)\rho_j\\
		&=1+\rho_j+\rho_j=1.
	\end{align*}
	Thus every cycle $f\in C_j^s$ with $s\ge 3$ satisfies $f=d(\widetilde H_j f)$.
\end{proof}

\section{Vanishing of the Targets}\label{sec:ce}
Let $\sA_*=\bF_2[\xi_1,\xi_2,\dots]$ be the dual of the Steenrod algebra.
Write $P_*$ for the subalgebra of squares and $E_*$ for the corresponding quotient Hopf algebra,
$$P_*=P[\xi_1^2,\xi_2^2,\dots]\subset \sA_*,\qquad E_*=E[\bar \xi_1,\bar \xi_2,\dots].$$
For a left $\sA_*$-comodule $M$, the extension $P_*\to \sA_*\to E_*$ gives the Cartan--Eilenberg spectral sequence (see \cite[Theorem~A1.3.14 and Corollary~A1.3.15]{Ravenel})
\begin{equation}\label{eq:CE}
	\Ext_{P_*}^{s_1}\bigl(\bF_2,\Ext_{E_*}^{s_2}(\bF_2,M)\bigr)
	\Longrightarrow \Ext_{\sA_*}^{s_1+s_2}(\bF_2,M).
\end{equation}
We suppress the internal degree $t$ for readability.
The differential $d_r$ takes $(s_1,s_2)$ to $(s_1+r,s_2-r+1)$ and preserves $t$.

The quotient $E_*$ is exterior on the primitive generators $\bar\xi_i$.
In fact the left $E_*$-coaction on $\xi_i$ is $\bar\xi_i\otimes1+1\otimes\xi_i$ for $i>0$.
The square-free monomials give a basis of $\sA_*$ over $P_*$ and identify $\sA_*$ with $E_*\otimes P_*$ as a left $E_*$-comodule.
In particular the coinvariants are $P_*$.

Write $\Psi$ for the functor which doubles internal degrees and squares the coaction coefficients.
We regard $\Psi M$ as a $P_*$-comodule or as an $\sA_*$-comodule by inclusion.
For $M=\bF_2$ the edge homomorphism from row zero in (\ref{eq:CE}) is induced by $P_*\subset \sA_*$.
Under the isomorphism $\sA_*\to P_*$ given by squaring, it is the power operation $F=\Sq^0$.

\subsection{The \texorpdfstring{$\sA_*$}{A*}-comodule \texorpdfstring{$R$}{R}}
Define an $\sA_*$-comodule $V=\Span_{\bF_2}(x_0,x_1,\dots)$, where the degree of $x_i$ is $2^i$ and
$$\psi(x_i)=\sum_{k=0}^i\xi_{i-k}^{2^k}\otimes x_k\qquad(i\ge 0).$$
Then $V/\bF_2 x_0\cong\Psi V$ as $\sA_*$-comodules via $\overline{x}_{i+1}\mapsto\Psi x_i$.

Consider the symmetric algebra
$$R=\operatorname{Sym}(V)=\bF_2[x_0,x_1,\dots].$$
It is also an $\sA_*$-comodule by extending $\psi$ multiplicatively.
Write $R_m=\operatorname{Sym}^m(V)$ for the component of symmetric degree $m$ and set $R_{-1}=0$.
For $m\ge 0$ and $q>0$ let
$$Z_m^q=\Ker\big(\delta: R_m\otimes R_q\longrightarrow R_{m-1}\otimes R_{q+1}\big),$$
where $\delta$ is the derivation of $R\otimes R$ determined by
$$\delta(x_i\otimes 1)=1\otimes x_i,\qquad \delta(1\otimes x_i)=0.$$
For $m\ge 1$ we have short exact sequences
\begin{equation}\label{eq:koszul}
	0\longrightarrow Z_m^q\longrightarrow R_m\otimes R_q \fto{\delta} Z_{m-1}^{q+1}\longrightarrow 0.
\end{equation}
To prove (\ref{eq:koszul}), put $u_i=x_i\otimes 1$, $v_i=1\otimes x_i$ and $A=\bF_2[u_0^2,u_1^2,\dots]$.
Since
$$\delta(u_i^2)=2u_iv_i=0,$$
the differential $\delta$ is $A$-linear.
Every monomial in the $u_i$ factors uniquely as a monomial in $A$ times a square-free monomial in the $u_i$.
Identifying each square-free monomial $u_{i_1}\cdots u_{i_k}$ with the exterior monomial $e_{i_1}\cdots e_{i_k}$ gives an isomorphism of complexes
$$
	(R\otimes R,\delta)\cong A\otimes\big(E[e_0,e_1,\dots]\otimes\bF_2[v_0,v_1,\dots],d\big),
$$
where $d(e_i)=v_i$ and $d(v_i)=0$.
The second factor is the Koszul complex on $v_0,v_1,\dots$.
For each $n\ge 0$, the sequence $v_0,\dots,v_n$ is regular in $\bF_2[v_0,\dots,v_n]$, so its Koszul complex has homology $\bF_2$.
Passing to the union gives
$$H(R\otimes R,\delta)\cong A.$$
Since $A$ is concentrated in second symmetric degree zero, every cycle in $Z_{m-1}^{q+1}$ is the image under $\delta$ of an element of $R_m\otimes R_q$.

\begin{lemma}\label{lem:rows}
	Let $m\ge 0$ and $\varepsilon=m\bmod 2$.
	As $P_*$-comodules we have
	\begin{align*}
		\Ext_{E_*}^0(\bF_2,R_m)&=x_0^\varepsilon (R_{\lfloor m/2\rfloor})^2,\\
		\Ext_{E_*}^q(\bF_2,R_m)&\cong\Sus^{-q}\Psi Z_m^q\qquad(q>0),
	\end{align*}
	where $\Sus$ shifts internal degree up by one.
\end{lemma}

\begin{proof}
	We also write $\psi$ for the induced $E_*$-coaction on $V$.
	Passing to the quotient $\sA_*\to E_*$ gives
	$$\psi(x_0)=1\otimes x_0,\qquad
	\psi(x_i)=1\otimes x_i+\bar\xi_i\otimes x_0\qquad(i>0).$$
	The graded dual $E_*^\vee$ is the exterior algebra on the classes $Q_i$ dual to the $\bar\xi_{i+1}$.
	Note that $Q_i$ acts on $R$ by $x_0\partial/\partial x_{i+1}$.

	Over the exterior algebra $E[Q_i]$, the trivial module has a periodic free resolution with each differential given by multiplication by $Q_i$.
	Tensoring these resolutions and applying $\operatorname{Hom}_{E_*^\vee}(-,R)$ gives the cochain complex
	\begin{gather*}
		R\otimes\bF_2[y_0,y_1,\dots],\qquad |y_i|=2^{i+1}-1,\\
		d=\sum_{i\ge 0}y_i Q_i=x_0D,\qquad
		D=\sum_{i\ge 0}y_i\frac{\partial}{\partial x_{i+1}}.
	\end{gather*}
	The total degree in the $y_i$ is the cohomological degree $q$, and $|y_i|$ denotes the internal degree.
	Only finitely many generators occur in any fixed internal degree.
	Since $d$ preserves the total degree in the $x_i$, the summand of $x$-degree $m$ computes $\Ext_{E_*}^*(\bF_2,R_m)$.

	Multiplication by $x_0$ is injective, so $\Ker d=\Ker D$.
	Ignoring internal degrees, $D$ is the differential $\delta$ above with $u_i=x_{i+1}$, $v_i=y_i$ and an extra variable $x_0$ on which $D$ vanishes.
	The Koszul calculation shows that every $D$-cycle of positive cohomological degree is a $D$-boundary, while
	$$\Ker(D|_R)=\bF_2[x_0,x_1^2,x_2^2,\dots].$$
	In a monomial of $x$-degree $m$ in this kernel, the exponent of $x_0$ has parity $\varepsilon$ and all other exponents are even.
	Thus the monomial has the form $x_0^\varepsilon f^2$ with $f\in R_{\lfloor m/2\rfloor}$, proving the first formula.

	Now suppose $q>0$ and put $\bar R=R/(x_0)\cong\operatorname{Sym}(\Psi V)$.
	Reduction modulo $x_0$ makes $d$ zero.
	We claim that reduction induces an injection
	$$\Ext_{E_*}^q(\bF_2,R)\longrightarrow
	\Ext_{E_*}^q(\bF_2,\bar R)$$
	whose image is the kernel of the operator $\bar D$ induced by $D$.
	Indeed, every $d$-cycle $z$ is a $D$-cycle, so its reduction $\bar z$ lies in $\Ker\bar D$.
	If $\bar z$ represents zero, then $\bar z=0$ as a cochain because the reduced differential vanishes.
	Thus $z=x_0w$ for some $w$.
	Then $0=Dz=x_0Dw$, so $Dw=0$.
	As $w$ still has cohomological degree $q>0$, the Koszul calculation gives $w=Db$ for some $b$.
	Hence $z=x_0Db=db$, proving injectivity.
	Conversely, every $\bar D$-cycle lifts to a $D$-cycle by taking the same polynomial in the $x_{i+1}$ and $y_i$, since $D$ does not involve $x_0$.

	It remains to identify this kernel as a $P_*$-comodule.
	The $E_*$-coaction on $\bar R$ is trivial, so the cochain complex for $\bar R$ has zero differential and
	$$\Ext_{E_*}^*(\bF_2,\bar R)=\bar R\otimes\bF_2[y_0,y_1,\dots].$$
	Here multiplication by $y_i$ corresponds to shifting the $i$th periodic resolution by one step.
	To determine the coaction on the $y_i$, consider the short exact sequence
	$$0\longrightarrow\bF_2 x_0\longrightarrow V\longrightarrow\Psi V\longrightarrow 0.$$
	The inner $\Ext$ groups in (\ref{eq:CE}) are the derived functors of $E_*$-coinvariants with values in $P_*$-comodules.
	In particular, both reduction and the connecting homomorphism respect the $P_*$-coaction.
	To compute the connecting homomorphism, lift $\overline{x}_{i+1}$ to $x_{i+1}$ and apply $d$.
	This gives
	$$\Ext_{E_*}^0(\bF_2,\Psi V)\longrightarrow \Ext_{E_*}^1(\bF_2,\bF_2 x_0),\qquad
	\overline{x}_{i+1}\longmapsto x_0y_i.$$
	This sends a basis to a basis, and $x_0$ spans a trivial comodule in degree one.
	Thus the $y_i$ span a copy of $\Sus^{-1}\Psi V$.
	In bidegree $(m,q)$ we take $m$ factors from the $\overline{x}_{i+1}$ and $q$ from the $y_i$.
	Multiplication therefore gives isomorphisms of $P_*$-comodules
	\begin{align*}
		\Ext_{E_*}^q(\bF_2,\operatorname{Sym}^m(\Psi V))
		&\cong\operatorname{Sym}^m(\Psi V)\otimes\operatorname{Sym}^q(\Sus^{-1}\Psi V)\\
		&\cong\Sus^{-q}\Psi(R_m\otimes R_q).
	\end{align*}
	Under this identification $\bar D$ sends $\overline{x}_{i+1}$ to $y_i$ and kills $y_i$, just as $\delta$ sends $u_i$ to $v_i$ and kills $v_i$.
	Its kernel in bidegree $(m,q)$ is therefore $\Sus^{-q}\Psi Z_m^q$.
\end{proof}

The reason we study $R$ is the following connection to the Cartan--Eilenberg spectral sequence (\ref{eq:CE}) for $M=\bF_2$.
\begin{corollary}\label{cor:trivial-coefficients}
	For $q>0$ there is an isomorphism of $P_*$-comodules
	$$\Ext_{E_*}^q(\bF_2,\bF_2)\cong\Sus^{-q}\Psi R_q.$$
\end{corollary}

\begin{proof}
	Since $R_0=\bF_2$, Lemma~\ref{lem:rows} with $m=0$ gives
	$$\Ext_{E_*}^q(\bF_2,\bF_2)=\Ext_{E_*}^q(\bF_2,R_0)\cong\Sus^{-q}\Psi Z_0^q.$$
	The target of $\delta$ in the definition of $Z_0^q$ is zero because $R_{-1}=0$.
	Thus
	\begin{align*}
		Z_0^q&=\Ker\bigl(\delta:R_0\otimes R_q\longrightarrow R_{-1}\otimes R_{q+1}\bigr)\\
		&=R_0\otimes R_q\cong R_q.\qedhere
	\end{align*}
\end{proof}

\subsection{A Recursive Argument for Vanishing}
In the next subsection we reduce vanishing just above a power of two to vanishing at a power of two.
Starting from a hypothetical nonzero group on the Adams second page, we use the Cartan--Eilenberg spectral sequence to lower the exponent one step at a time.
The estimates below control how the coefficients and the offset from the power of two change at each step.

\begin{lemma}\label{lem:step}
	Let $M=R_m\otimes\bigotimes_{\nu=1}^r R_{h_\nu}$ be a tensor product of total symmetric degree $b=m+\sum_\nu h_\nu$.
	If $b>0$, choose the first factor so that $m>0$.
	Let $a\ge 0$, $j\ge 1$ and $u$ be integers and suppose that
	$$\Ext_{\sA_*}^{a,2^j+u}(\bF_2,M)\neq 0.$$
	Let $\varepsilon\equiv m\bmod 2$.
	For nonnegative integers $s_1,s_2,c,l,i$ satisfying
	$$s_1+s_2=a,\qquad m+c+l=b,\qquad i\le\min(m,s_1),$$
	define
	\begin{equation}\label{eq:step}
		(a',b',u')=
		\begin{cases}
			\bigl(a,\lfloor m/2\rfloor+l,(u-c-\varepsilon)/2\bigr) & \text{if }s_2=0,\\[2pt]
			\bigl(s_1-i,m+l+s_2,(u-c+s_2)/2\bigr) & \text{if }s_2>0.
		\end{cases}
	\end{equation}
	Then for some choice of these parameters, $u'$ is an integer and there exists a tensor product $M'$ of symmetric powers of $V$ with total symmetric degree $b'$ such that
	$$\Ext_{\sA_*}^{a',2^{j-1}+u'}(\bF_2,M')\neq 0.$$
\end{lemma}

\begin{proof}
	Put $t=2^j+u$.
	To apply Lemma~\ref{lem:rows} to $R_m$, we filter each remaining factor $R_h$ by powers of $x_0$.
	Since $\psi(x_0)=1\otimes x_0$, the subspaces
	$$\mathcal F^k R_h=x_0^k R_{h-k}\qquad(0\le k\le h+1)$$
	are subcomodules.
	Using $|x_0|=1$ and $V/\bF_2 x_0\cong\Psi V$, we obtain
	$$\mathcal F^k R_h/\mathcal F^{k+1} R_h
	\cong\Sus^k\operatorname{Sym}^{h-k}(V/\bF_2 x_0)
	\cong\Sus^k\Psi R_{h-k}\qquad(0\le k\le h).$$

	If $\Ext$ vanishes in bidegree $(a,t)$ for every successive quotient of a finite filtration, the long exact sequences give vanishing for the whole comodule.
	Applying this to one factor at a time, choose $0\le c_\nu\le h_\nu$ and put
	$$c=\sum_\nu c_\nu,\qquad N=\bigotimes_\nu R_{h_\nu-c_\nu},\qquad l=\sum_\nu(h_\nu-c_\nu)$$
	so that
	$$\Ext_{\sA_*}^{a,t}(\bF_2,R_m\otimes\Sus^c\Psi N)\neq 0.$$
	Here $c$ is the total suspension, $l$ is the total symmetric degree of $N$, and $b=m+c+l$.

	Put $W=\Sus^c\Psi N$. Since $W$ has trivial $E_*$-coaction, $\Ext_{E_*}^0(\bF_2,W)=W$.
	The external product gives a map
	$$\Ext_{E_*}^{s_2}(\bF_2,R_m)\otimes W
	\longrightarrow\Ext_{E_*}^{s_2}(\bF_2,R_m\otimes W).$$
	This map respects the $P_*$-coaction since it is the product of the components of symmetric bidegrees $(m,0)$ and $(0,1)$ in the $P_*$-comodule algebra
	$\Ext_{E_*}^*(\bF_2,R\otimes\operatorname{Sym}(W))$ (see \cite[Theorem~A1.3.14(a)]{Ravenel}).
	Each $Q_i$ acts only on $R_m$, so the cochain complex in the proof of Lemma~\ref{lem:rows} for $R_m\otimes W$ is the one for $R_m$ tensored with $W$.
	The product sends $[z]\otimes w$ to $[z\otimes w]$ and is therefore an isomorphism.
	Since the abutment is nonzero in bidegree $(a,t)$, some term on the second page with $s_1+s_2=a$ satisfies
	$$\Ext_{P_*}^{s_1,t}\bigl(\bF_2,\Ext_{E_*}^{s_2}(\bF_2,R_m)\otimes\Sus^c\Psi N\bigr)\neq 0.$$

	Squaring identifies $\sA_*$ with $P_*$ and doubles internal degrees.
	Thus for any $\sA_*$-comodule $W$ and integer $d$ we have
	$$
		\Ext_{P_*}^{s_1,t}(\bF_2,\Sus^d\Psi W)\cong
		\begin{cases}
			\Ext_{\sA_*}^{s_1,(t-d)/2}(\bF_2,W) & t-d\text{ even},\\
			0 & t-d\text{ odd}.
		\end{cases}
	$$
	In particular, for a nonzero term the new internal degree is
	$$(t-d)/2=2^{j-1}+u',\qquad u'=(u-d)/2\in\bZ.$$

	\emph{Case $s_2=0$.}
	By Lemma~\ref{lem:rows}, the inner $\Ext$ group for $R_m$ is
	$$x_0^\varepsilon(R_{\lfloor m/2\rfloor})^2\cong\Sus^\varepsilon\Psi R_{\lfloor m/2\rfloor},$$
	since squaring a polynomial squares its coaction coefficients.
	Thus $d=c+\varepsilon$ and $s_1=a$, giving
	$$\Ext_{\sA_*}^{a,(t-c-\varepsilon)/2}(\bF_2,R_{\lfloor m/2\rfloor}\otimes N)\neq 0.$$
	This gives the first case of (\ref{eq:step}).

	\emph{Case $s_2>0$.}
	By Lemma~\ref{lem:rows}, $\Ext_{E_*}^{s_2}(\bF_2,R_m)\cong\Sus^{-s_2}\Psi Z_m^{s_2}$, so $d=c-s_2$.
	Put
	$$t'=(t-c+s_2)/2,\qquad G^p(W)=\Ext_{\sA_*}^{p,t'}(\bF_2,W\otimes N).$$
	We have $G^{s_1}(Z_m^{s_2})\neq 0$.
	It remains to replace $Z_m^{s_2}$ by a tensor product of symmetric powers.

	The derivation $\delta$ commutes with the coaction since it sends the first copy of $V$ identically to the second and kills the second.
	For $n\ge 1$ and $q>0$, the short exact sequence (\ref{eq:koszul}) therefore gives
	$$G^{p-1}(Z_{n-1}^{q+1})\longrightarrow G^p(Z_n^q)
	\longrightarrow G^p(R_n\otimes R_q).$$
	If the middle group is nonzero and the right-hand group vanishes, the left-hand group is nonzero.
	Starting with $(p,n,q)=(s_1,m,s_2)$, we can then replace $(p,n,q)$ by $(p-1,n-1,q+1)$.
	This process stops by the time $n=0$ or $p=0$, since $Z_0^q=R_q$ and $G^{-1}=0$.
	Hence for some $0\le i\le\min(m,s_1)$ we have
	$$G^{s_1-i}(R_{m-i}\otimes R_{s_2+i})\neq 0.$$
	The new total symmetric degree is $(m-i)+(s_2+i)+l=m+l+s_2$, giving the second case of (\ref{eq:step}).
\end{proof}

To see why the total symmetric degree matters, start with trivial coefficients and let $u$ be the offset from a power of two.
If the nonzero term lies in row $s_2>0$ of (\ref{eq:CE}), then (\ref{eq:step}) gives a new offset $u'=(u+s_2)/2$ and total symmetric degree $b'=s_2$.
Thus $u'$ can exceed $u$, but $u'-b'=(u-s_2)/2$ is less than $u/2$.

\begin{proposition}[Bounds for the iteration]\label{prop:bounds}
	For a step from $(a,b,u)$ to $(a',b',u')$ as in Lemma~\ref{lem:step}, put
	$$v=u-b,\qquad D=2a+b+\max(0,-u)$$
	and define $v'$ and $D'$ by the same formulas with primed variables.
	Then
	\begin{enumerate}
		\item $v'\le v/2$.
		\item If $v'\ge 0$, then $a'-v'\ge a-v$.
		\item $D'\le D$, with equality only if $b=b'=0$, $a'=a$ and $u'=u/2\ge 0$.
	\end{enumerate}
\end{proposition}

\begin{proof}
	Use the parameters of (\ref{eq:step}).
	Substituting $b=m+c+l$ and $m=2\lfloor m/2\rfloor+\varepsilon$ gives
	$$
		2v'=\begin{cases}
			v-l & s_2=0,\\
			v-m-l-s_2 & s_2>0.
		\end{cases}
	$$
	This proves the first assertion.
	Since $a=s_1+s_2$, the same calculation gives
	$$
		(a'-v')-(a-v)=
		\begin{cases}
			v'+l & s_2=0,\\
			v'+m+l-i & s_2>0.
		\end{cases}
	$$
	Both expressions are nonnegative when $v'\ge 0$, since $i\le m$ in the second case.

	To compare $D$ and $D'$, first observe that
	$$
		(2a+b)-(2a'+b')=
		\begin{cases}
			c+\lceil m/2\rceil & s_2=0,\\
			c+s_2+2i & s_2>0.
		\end{cases}
	$$
	In both cases $2u'\ge u-c-1$.
	Since $u'$ is an integer,
	$$u'\ge\lfloor (u-c)/2\rfloor\ge\min(0,u-c)\ge\min(0,u)-c.$$
	Thus $\max(0,-u')\le\max(0,-u)+c$.
	It follows that $D-D'$ is at least $\lceil m/2\rceil$ in the first case and at least $s_2+2i$ in the second.

	Equality $D'=D$ therefore requires $s_2=m=0$.
	By our choice of the first factor, $b=0$, so $a'=a$, $b'=0$ and $u'=u/2$.
	If $u<0$, then $D-D'=-u/2>0$.
	This proves the last assertion.
\end{proof}

\begin{lemma}\label{lem:negative}
	Let $M$ be a tensor product of symmetric powers of $V$ of total symmetric degree $b$.
	Let $a,j\ge 0$ and $u<b$ be integers. Then
	$$\Ext_{\sA_*}^{a,2^j+u}(\bF_2,M)=0
	\qquad\text{if }j\ge 2a+b+\max(0,-u).$$
\end{lemma}

\begin{proof}
	Suppose the group is nonzero.
	Apply Lemma~\ref{lem:step} repeatedly, lowering $j$ by one each time.
	Let $v_k,D_k$ denote the quantities of Proposition~\ref{prop:bounds} after $k$ steps.
	By hypothesis, the initial values satisfy
	$$v_0=u-b<0,\qquad D_0=2a+b+\max(0,-u)\le j.$$
	Since $v_{k+1}\le v_k/2$, every $v_k$ is negative.
	Thus at each step either the total symmetric degree is positive or the offset is negative.
	In particular $D_k>0$, and Proposition~\ref{prop:bounds} gives $D_{k+1}\le D_k-1$ whenever $k<j$.
	After $j$ steps we obtain $0<D_j\le D_0-j\le 0$, a contradiction.
\end{proof}

\subsection{Vanishing at and near a power of two}

\begin{proof}[Proof of Theorem~\ref{thm:power-vanishing}]
	Let $s\ge 3$ and $j\ge 2s-4$.
	Apply (\ref{eq:CE}) with $M=\bF_2$ in internal degree $2^{j+1}$.
	The term in bidegree $(s,0)$ on the second page is
	$$\Ext_{P_*}^{s,2^{j+1}}(\bF_2,\bF_2)\cong E_2^{s,2^j},$$
	and its edge homomorphism to $E_2^{s,2^{j+1}}$ is $F$.
	No differential can leave bidegree $(s,0)$.
	To prove that $F$ is injective, it suffices to rule out incoming differentials.

	A $d_r$ hitting $(s,0)$ would start at $(s_1,s_2)=(s-r,r-1)$, so $s_1+s_2=s-1$ and $s_2>0$.
	By Corollary~\ref{cor:trivial-coefficients}, the corresponding term on the second page is
	$$\Ext_{P_*}^{s_1,2^{j+1}}\bigl(\bF_2,\Ext_{E_*}^{s_2}(\bF_2,\bF_2)\bigr)
	\cong\Ext_{P_*}^{s_1,2^{j+1}}(\bF_2,\Sus^{-s_2}\Psi R_{s_2}).$$
	Removing the shift gives internal degree $2^{j+1}+s_2$, which must be even for this group to be nonzero.
	For even $s_2$, halving the degrees identifies the group with
	$$\Ext_{\sA_*}^{s_1,2^j+s_2/2}(\bF_2,R_{s_2}).$$
	Here the offset $u=s_2/2$ is less than the total symmetric degree $b=s_2$, and
	$$2s_1+b+\max(0,-u)=2s-2-s_2\le 2s-4\le j.$$
	The group vanishes by Lemma~\ref{lem:negative}, ruling out every possible source.

	Thus $F$ is injective for every $j\ge 2s-4$.
	Since the exponent increases by one with each application of $F$, the composite $F^{s-3}$ is injective as well.
	By Theorem~\ref{thm:power} this composite is zero, forcing $E_2^{s,2^j}=0$.
\end{proof}

\begin{proof}[Proof of Theorem~\ref{thm:gap}]
	If $u=0$, then $j\ge 2s-1$ and the result follows from Theorem~\ref{thm:power-vanishing}.
	Assume $u>0$ and suppose $E_2^{s,2^j+u}\neq 0$.
	Starting with $M_0=\bF_2$ and $(a_0,b_0,u_0)=(s,0,u)$, apply Lemma~\ref{lem:step} repeatedly.
	After $k$ steps we have
	$$\Ext_{\sA_*}^{a_k,2^{j-k}+u_k}(\bF_2,M_k)\neq 0,$$
	where $b_k$ is the total symmetric degree of $M_k$.
	As in Proposition~\ref{prop:bounds}, put $v_k=u_k-b_k$ and $D_k=2a_k+b_k+\max(0,-u_k)$.
	Stop at the first $n$ such that $b_n=u_n=0$ or $n=j$.

	We first bound the number of steps at which $D$ is unchanged.
	If $D_k=D_{k-1}$, Proposition~\ref{prop:bounds} gives $b_{k-1}=b_k=0$ and $u_k=u_{k-1}/2\ge 0$.
	In fact $u_{k-1}>0$, since otherwise we would already have stopped.
	Thus $u_k$ is a positive integer.
	Iterating $v_k\le v_{k-1}/2$ from $v_0=u$ gives
	$$1\le v_k=u_k\le u/2^k.$$
	Hence $k\le\lfloor\log_2 u\rfloor=\ell(u)-1$.
	Since $D_0=2s$ and every other step decreases $D$ by at least one, we obtain
	$$D_n\le 2s-n+\ell(u)-1\le j-n.$$

	The group at step $n$ is nonzero, so Lemma~\ref{lem:negative} forces $v_n\ge 0$.
	Since $v_{k+1}\le v_k/2$, every $v_k$ is nonnegative.
	We may therefore apply the second assertion of Proposition~\ref{prop:bounds} at every step to get
	$$a_n\ge a_n-v_n\ge a_0-v_0=s-u\ge 3.$$
	Now $j-n\ge D_n\ge 2a_n>0$, so the iteration stopped because $b_n=u_n=0$.
	As $b_n=0$, all the coefficient factors are $R_0=\bF_2$.
	Thus $E_2^{a_n,2^{j-n}}\neq 0$, contradicting Theorem~\ref{thm:power-vanishing} since $j-n\ge 2a_n-4$.
\end{proof}


\makebibliography

\end{document}